\documentclass[11pt,a4paper]{amsart}
\usepackage[T1]{fontenc}
\usepackage[utf8]{inputenc}
\usepackage{lmodern}
\usepackage{microtype}
\usepackage{mathtools,amssymb}
\usepackage[margin=28mm]{geometry}
\usepackage{booktabs}
\usepackage{enumitem}
\usepackage[colorlinks=true,linkcolor=blue,citecolor=blue,urlcolor=blue]{hyperref}
\numberwithin{equation}{section}
\newtheorem{theorem}{Theorem}[section]
\newtheorem{proposition}[theorem]{Proposition}
\newtheorem{lemma}[theorem]{Lemma}
\newtheorem{corollary}[theorem]{Corollary}
\theoremstyle{definition}
\newtheorem{definition}[theorem]{Definition}

\theoremstyle{remark}
\newtheorem{remark}[theorem]{Remark}
\DeclareMathOperator{\conv}{conv}
\DeclareMathOperator{\aff}{aff}
\DeclareMathOperator{\spanlin}{span}
\DeclareMathOperator{\vol}{vol}

\DeclareMathOperator{\inter}{int}
\newcommand{\R}{\mathbb R}
\newcommand{\sphere}{\mathbb{S}}

\newcommand{\cP}{\mathcal P}

\newcommand{\ip}[2]{\langle #1,#2\rangle}
\setlist[enumerate]{label=\textup{(\roman*)},leftmargin=2em}
\title[Corrigendum: inscribed polytopes]{Corrigendum to\\
``Maximum volume polytopes inscribed in the unit sphere'' [Monatsh. Math. 181 (2016), 341-354]}

\address{\'Akos G.Horv\'ath, Dept. of Algebra and Geometry, Budapest University of Technology,
Egry J\'ozsef u. 1., Budapest, Hungary, 1111}
\email{g.horvath.akos@ttk.bme.hu}
\address{Zsolt L\'angi, Bolyai Institute, University of Szeged, Aradi v\'ertan\'uk tere 1., Szeged, Hungary, 6720, and\\
Institute of Computer Science, University of Duna\'ujv\'aros, T\'ancsics Mih\'aly utca 1/A, Duna\'ujv\'aros, Hungary, 2400
}
\email{zlangi@server.math.u-szeged.hu}


\begin{document}
\begin{abstract}
We acknowledge an error in Theorem 3 of the paper ``Maximum volume polytopes inscribed in the unit sphere'' [Monatsh. Math. 181 (2016), 341-354].
\end{abstract}
\maketitle

It was pointed to us by Gabriel Jarry-Bolduc \cite{Bolduc} that the proof of \cite[Theorem 3]{HL} is incorrect.
In particular, let $\cP_d(n)$ denote the family of $d$-dimensional convex polytopes with
exactly $n$ vertices on the Euclidean unit sphere $\sphere^{d-1}$, and for any $P \in cP_d(n)$, let $V(P)$ denote the vertex set of $P$.
Then Theorem~3 of \cite{HL} asserts that a polytope in $\cP_d(d+3)$ satisfying Property Z, introduced in \cite[Definition 1]{HL}, is the
convex hull of three regular simplices contained in mutually orthogonal linear subspaces; if $d$ is even, the theorem additionally assumes
that the polytope is not cyclic.  Using this fact the theorem finds the maximum of the volumes of the polytopes in $\cP_d(d+3)$ if $d$ is odd, and gives a partial answer for this problem if $d$ is even.

Before explaining the error, we recall the definition of Property Z.

\begin{definition}\label{defn:propertyz}
A polytope $P\in\cP_d(n)$ has \emph{Property Z} if, for every
$p\in V(P)$, there is a neighborhood $U_p$ of $p$ in $S^{d-1}$ such
that
\[
 \vol_d\bigl(\conv((V(P)\setminus\{p\})\cup\{q\})\bigr)
 \leq\vol_d(P)\qquad(q\in U_p).
\]
\end{definition}

The error occurs on page~349 of \cite{HL}.  Let $A$ be the vertex
class corresponding to a repeated point of the contracted Gale
diagram of the polytope $P$.  The application of \cite[Lemma 2]{HL} yields
\begin{equation}\label{eq:error-valid-conclusion}
 \ip{q}{p-p'}=0
 \quad\text{for }p,p'\in A,
 \quad q\in V(P)\setminus A,
\end{equation}
which implies
\[
 \spanlin(A-A)\perp\spanlin(V(P)\setminus A),
\]
where $\spanlin(\cdot)$ denotes linear hull. The proof replaces $\spanlin(A-A)$ by $\spanlin A$ without establishing
$0\in\aff A$.  This extra condition does not follow from Property Z.

Here, with Proposition~\ref{prop:corrected-blocks}, we present a version of \cite[Theorem 3]{HL} that can be obtained using the arguments in the proof of this theorem. Then we construct a $7$-dimensional polytope $P_*$ that the structural part of the proof of \cite[Theorem 3]{HL}, namely that
\begin{enumerate}
\item if $d$ is odd, then any $P \in \cP_d(d+3)$ satisfying Property Z is the convex hull of three regular simplices centered at $o$ and contained in mutually orthogonal linear subspaces, and
 \item the same is true if $d$ is even and $P$ is not a cyclic polytope,
\end{enumerate}
is false.

\section{The corrected version of \cite[Theorem 3]{HL}}
\label{sec:local-tools}

First we recall the necessairy tools. For a simplicial polytope $P$ with labeled vertices, the combinatorial structure of $P$ is invariant under sufficiently small perturbations of the vertices.  In this case the volume $\vol_d(P)$ of $P$ can be written as $\frac{1}{d!}$ times the sum of the determinants of the vertices of every (suitably oriented) facet of $P$. This function is a smooth, more specifically an affine, function of every vertex $p$. In addition, if $P$ has Property Z, then
\begin{equation}\label{eq:local-gradient}
 \nabla_pF=\lambda_p p,\qquad \lambda_p>0,
\end{equation}
where $\nabla_p$ denotes the gradient of the volume of $P$, as a funciton of $p$.

Indeed, the restriction of a nonconstant affine function to the unit
sphere has a local maximum precisely in the direction of its linear
part (see also \cite[Lemma 1]{HL}).  We note that here the linear part is nonzero: moving a vertex farther
along a ray from the convex hull of the other vertices strictly
increases volume. The above determinant formula can be used with oriented
signs, so this observation does not require the origin to be inside $P$.

We restate \cite[Lemma 2]{HL} in the following form.

\begin{lemma}\label{lem:interchange}
Let $P$ be a simplicial polytope with Property Z, and let $p,q_1,q_2$
be distinct vertices, where both $q_1$ and $q_2$ are adjacent to $p$.
Suppose that every facet containing $p$ contains at least one of
$q_1,q_2$, and interchanging $q_1$ and $q_2$ preserves the facets
containing $p$.  Then
\[
 \ip{p}{q_1-q_2}=0,
 \qquad \|p-q_1\|=\|p-q_2\|.
\]
\end{lemma}

Next we recall the necessary facts related to Gale diagrams. A planar Gale
transform of a $d$-polytope with $d+3$ vertices is obtained from a
basis of the kernel of its augmented vertex matrix.  A subset of
vertices is a proper face exactly when the origin lies in the relative
interior of the convex hull of the complementary Gale vectors.
Any point set in the plane defining the same face structure is called a Gale diagram of $P$.
For a simplicial polytope, a certain type Gale diagram, called \emph{contracted Gale diagram}, can be
represented by an odd regular polygon in which each vertex has a positive multiplicity. In this, the complement of the vertex set of a facet of $P$ corresponds to a triangle containing the origin $o$. These standard
combinatorial properties are reviewed in \cite[Sections~3-4]{HL}.

\begin{proposition}
\label{prop:corrected-blocks}
Let $P\in\cP_d(d+3)$ be simplicial and satisfy Property Z.  Suppose that
its contracted Gale diagram has $\ell$ distinct polygon vertices,
of multiplicities $m_1,\ldots,m_\ell$, and let $A_i\subset V(P)$
be the corresponding vertex classes.  Then there is an orthogonal
decomposition
\begin{equation}\label{eq:corrected-splitting}
 \R^d=W\oplus D_1\oplus\cdots\oplus D_\ell,
 \qquad \dim W=\ell-3,\quad \dim D_i=m_i-1,
\end{equation}
such that
\[
 \conv A_i=c_i+S_i,\qquad c_i\in W,
\]
where $S_i\subset D_i$ is a regular simplex centered at the origin.
If $m_i\geq2$, its circumradius is
$\sqrt{1-\|c_i\|^2}$.  If $m_i=1$, then $D_i=\{0\}$,
$S_i=\{0\}$, and $\|c_i\|=1$.
In addition, we have
\[
P = \conv \left( \sum_{i=1}^{\ell} (c_i + S_i) \right)
\]
\end{proposition}

\begin{proof}
From the properties of Gale diagrams two combinatorial properties can be derived:
\begin{itemize}
\item every facet omits at most one vertex of each $A_i$, and
\item arbitrary permutations within any of the $A_i's$ preserve the facet structure of $P$.
\end{itemize}

If $m_i\geq3$, choose three distinct vertices $p,q_1,q_2\in A_i$.
Every pair in $A_i$ is an edge: a facet contains at least $m_i-1$
vertices of this class, and permutations within the class supply a
facet containing any prescribed pair.  The hypotheses of
Lemma~\ref{lem:interchange} therefore hold.  It follows that all
pairwise distances in $A_i$ are equal.  The points are distinct, so
they form a regular $(m_i-1)$-simplex.  For $m_i=2$ this conclusion
holds for any segment, and for $m_i=1$ it is vacuous.  In particular,
\[
 D_i:=\spanlin(A_i-A_i),\qquad \dim D_i=m_i-1.
\]

Next take $p\in A_j$, $j\ne i$, and distinct $q_1,q_2\in A_i$.
A facet containing $p$ contains at least $m_i-1$ vertices of $A_i$.
The permutation property shows that $p$ is adjacent to each member
of $A_i$.  Lemma~\ref{lem:interchange} again applies and yields
\begin{equation}\label{eq:correct-difference-orthogonality}
 D_i\perp\spanlin A_j\qquad(i\ne j).
\end{equation}
The spaces $D_i$ are consequently pairwise orthogonal.  Let $W$ be
the orthogonal complement of their sum.  Since
$\sum_i m_i=d+3$, its dimension is $\ell-3$.

By \eqref{eq:correct-difference-orthogonality},
$A_i\subset W\oplus D_i$.  All points of $A_i$ have the same
projection $c_i$ on $W$, because their differences belong to $D_i$.
The translated vertices $A_i-c_i$ have equal norm
$\sqrt{1-\|c_i\|^2}$ and form a full-dimensional regular simplex
in $D_i$.  The circumcenter of such a simplex is unique and equals
its centroid; here that center is the origin.
\end{proof}

Note that if, in Proposition~\ref{prop:corrected-blocks}, $\ell=3$, then $\dim W = 0$. Thus,
Proposition~\ref{prop:corrected-blocks} yields the following corollary.

\begin{corollary}\label{cor:triangle-gale}
Under the hypotheses of Proposition~\ref{prop:corrected-blocks}, if
the contracted Gale diagram is a triangle, then $P$ is the convex hull of three regular simplices in mutually orthogonal linear subspaces.
\end{corollary}

\begin{proof}
Here we have $W=\{ o \}$ and all the $c_i$ vanish.  A triangular
Gale diagram of a polytope has multiplicity at least two at each of
its vertices, since each corresponding open half plane must contain
at least two points of the diagram.  Thus the three simplices have positive
dimensions summing to $d$.
\end{proof}

\section{A seven-dimensional local maximum with Property Z}\label{sec:pentagon-local-maximum}

Write $\mathbb R^7=W\oplus E$, where $W=\mathbb R^2$ and
$E=\mathbb R^5$ are orthogonal.  Let
\[
 u_i=\left (\cos\left(\frac{2i\pi}{5} \right),\sin\left(\frac{2i\pi}{5} \right) \right)\in W,
 \qquad i = 0,1,2,3,4.
\]
Let $e_0,\ldots,e_4$ be an orthonormal basis of $E$.  For $0<t<1$
put
\begin{equation}\label{eq:audit-construction}
 p_i^\pm(t)=tu_i\pm \sqrt{1-t^2} e_i,
 \qquad
 P(t)=\conv \{p_i^+(t),p_i^-(t):0\leq i\leq4\}.
\end{equation}
The pairwise distinct points in \eqref{eq:audit-construction} lie on
$\sphere^6$, and hence they are all vertices of $P(t)$.  Their differences span $E$ and
their pairwise midpoints span $W$.  Their sum is zero.  Consequently
$P(t)$ is seven-dimensional and $o \in\inter P(t)$.

\begin{proposition}\label{prop:audit-facets}
The facets of $P(t)$ consist of both vertices of two consecutive
pairs, together with one vertex of each of the other three pairs.
In particular, $P(t)$ is simplicial and has $40$ facets.  Its volume is
\begin{equation}\label{eq:audit-volume}
 \vol_7 (P(t))
 =\frac{160\sin\frac{2\pi}{5}}{7!}\,t^2(1-t^2)^{5/2}.
\end{equation}
\end{proposition}

\begin{proof}
For simplicity, in the proof we write $P(t)$ as $P$.
Let $F$ be a facet of $P$, and let $\ell : \Re^7 \to \Re$ be the linear functional supporting $P$ in $F$; then $F = \{ x \in P : \ell(x) = h \}$ for $h \in \Re$.
Then
\[
\ell(x)=\langle v,x_W\rangle+\sum_jz_jx_{E,j},
\]
where $x = x_w + \sum_{j=0}^4 x_{E,j} e_j$ for some $x_w \in W$ and $x_{E,j} \in \Re$, and $v \in W$ and $z_j \in \Re$ are fixed.
If the supporting hyperplane $\{ x \in \Re^7 : \ell(x) =h \}$ contains both points $p_i^\pm$, then $z_i=0$ and $t\langle v,u_i\rangle=h$.
It cannot contain both points of three different pairs: three vertices
of a pentagon are affinely independent, so the resulting equations would yield $v=0$ and $h=0$.  But then the inequalities
$\ell(p_j^\pm)\leq0$ imply that $z_j=0$ for every value of $j$, contradicting
that the functional is nonzero. In particular, it contains at most seven points of the five pairs.
On the other hand, since $F$ is $6$-dimensional, it contains at least seven vertices. Thus, it contains exactly two full
pairs and one point of every other pair.  For the two full pairs,
$\langle v,u_i\rangle$ is maximal among the five vertices of the pentagon,
since $h\geq t\langle v,u_j\rangle+r|z_j|$ for every value of $j$.
Consequently, they correspond to consecutive vertices of the pentagon.
Conversely, an outward normal to any pentagon edge, together with
\[
 z_j=\varepsilon_j\,
 \frac{h-t\langle v,u_j\rangle}{r},\qquad
 \varepsilon_j\in\{-1,1\},
\]
on the other three indices, exposes exactly the asserted seven
vertices.  The determinant of these seven vectors has absolute value
$4t^2 \left( 1-t^2 \right)^{5/2} \sin \frac{2\pi}{5}>0$, so they are affinely independent.  There are
$5\cdot2^3=40$ facets.  Adding up the volumes of the pyramids with such a facet as base and with $o$ as apex proves
\eqref{eq:audit-volume}.
\end{proof}

\begin{theorem}\label{thm:audit-local-maximum}
Let $t_*=\sqrt{\frac{2}{7}}$, and $P_*=P(t_*)$. Then the volume of the polytope $P_*$ is locally maximal among the volumes of the elements of $\cP_d(d+3)$. In particular, $P_*$ satisfies Property Z. In addition, $P_*$ is not the convex hull of three simplices in mutually orthogonal
linear subspaces.
\end{theorem}

\begin{proof}
Let $Q \in \cP_d(d+3)$ be a polytope sufficiently close to $P_*$. Then $Q= \conv \{ q_i^\pm : i=0,1,\ldots,4 \}$, where $q_i^\pm=c_i\pm s_i \in \sphere^6$ for some $c_i , s_i \in \Re^7$ such that $c_i$ is close to $t_* u_i$, and $s_i$ is close to $\sqrt{1-t_*^2} e_i$.
Then the property $||c_i+s_i|| = ||c_i-s_i||=1$ yields that
\[
 \|c_i\|^2+\|s_i\|^2=1,\qquad \langle c_i,s_i\rangle=0.
\]
Since $P_*$ is simplicial, we may assume that $Q$ has the same face structure and that $o \in \inter(Q)$.
Orient $W\oplus E$ by the standard orientation of $W$ followed by
$e_0,\ldots,e_4$. Then, using the determinants formed by the vertex sets of the facets of $Q$,
we have
\begin{equation}\label{eq:local-polynomial}
 7!\vol_7(\conv (Q)  =32\sum_{i=0}^4\det(c_i,c_{i+1},s_0,\ldots,s_4),
\end{equation}
where $\det(a_1, a_2, \ldots, a_7)$ denotes the determinant with column vectors $a_1, a_2, \ldots, a_7$.

Indeed, the two full pairs contribute a factor $2$ each by
multilinearity. For the other three pairs, summing over the eight
sign choices cancels the midpoint terms and contributes a factor
$2^3$. The orientation signs are those at the base configuration,
where each cone volume comes from positively oriented vectors.

Let $H=\spanlin\{s_0,\ldots,s_4\}$, and note that $\dim H= 5$. Let $z_i$ be the
orthogonal projection of $c_i$ onto $H^\perp$, oriented compatibly
with the ordered vectors $s_0,\ldots,s_4$. Define
\[
D=\sqrt{\det(\langle s_i,s_j\rangle)_{i,j=0}^4}.
\]
Then, computing $\vol_7(Q)$ in this coordinate system, we have
\[
7!\vol_7(Q)=32D\sum_i\det_2(z_i,z_{i+1}).
\]

We show that for any five planar vectors $z_j$, where $j=0,1,\ldots,4$, we have
\begin{equation}\label{eq:pentagon-area-bound}
 \sum_j\det(z_j,z_{j+1})\leq \sin \left( \frac{2\pi}{5} \right)\sum_j\|z_j\|^2.
\end{equation}
To see this, identify the oriented plane of the vectors with the complex plane $\mathbb C$.
Then the length of $z_j$ is equal to its absolute value, and $\det(z_j,z_k)$ is the imaginary part of $\bar{z}_j z_k$.
Set $\omega = e^{\frac{2\pi}{5}I}$, where $I$ is the imaginary unit. We use discrete Fourier expansion on the numbers $z_i$ \cite{Terras}: the numbers $z_i$ can be uniquely written in the form
\[
z_i=\sum_{k=0}^4 a_k \omega^{k i}
\]
for some complex numbers $a_k$.
Substituting these expressions into the left-hand side of \eqref{eq:pentagon-area-bound} and simplifying yields
\[
 \sum_{j=0}^4 \det(z_j,z_{j+1}) = \sum_{j=0}^4 \bar{z}_j z_{j+1} = \sum_{k=0}^4 |a_k|^2 \sin \left( \frac{2\pi k}{5} \right).
\]
Similarly,
\[
\sum_{j=0}^4 |z_j|^2 = \sum_{j=0}^4 \bar{z}_j z_j = \sum_{k=0}^4 |a_k|^2 .
\]
Now, since $\sin \left( \frac{2\pi k}{5} \right) \leq \sin \left( \frac{2\pi}{5} \right)$ for any integer $k$, \eqref{eq:pentagon-area-bound} follows.

Next, set $X=\sum_i\|c_i\|^2$. Recall Hadamard's inequality, stating that the absolute value of a determinant does not exceed the product of the lengths of its column vectors. Using this fact and the AM-GM inequality, we obtain that
\[
 D\leq\prod_i\|s_i\|
 =\prod_i(1-\|c_i\|^2)^{1/2}
 \leq (1-X/5)^{5/2}.
\]
Since $\sum_i\|z_i\|^2\leq X$, it follows that
\[
 7!\vol_7(Q)
 \leq32\sin \frac{2\pi}{5} \,X(1-X/5)^{5/2}.
\]
On $[0,5]$, the function $X(1-X/5)^{5/2}$ attains its maximum
at $X_*=10/7=5t_*^2$, as follows by differentiation.
On the other hand, for $P_*$, all the inequalities above are equalities:
the $s_i$ are orthogonal with equal lengths, and the $c_i$ form
a centered regular pentagon in $H^\perp$. Thus every sufficiently
nearby configuration has volume at most $\vol_7(P_*)$.

Finally,
\[
 \langle p_i^+,p_i^-\rangle=-\frac37,\qquad
 \langle p_i^\varepsilon,p_j^\delta\rangle
 =\frac27\cos((i-j)\theta)\quad(i\ne j, \varepsilon, \delta \in \{ \pm 1 \}).
\]
Note that of these numbers is zero. On the other hand, the convex hull of simplices in three
mutually orthogonal linear subspaces would have orthogonal pairs of vertices
from different simplices, which is impossible.
\end{proof}

\begin{remark}\label{prop:comparison}
The local maximum of the volume of $P_*$ is not global.  Namely, an elementary computation shows that the convex hull $R$ of
regular simplices of dimensions $2,2,3$ of unit circumradius, centered at
the origin $o$ in mutually orthogonal subspaces of $\Re^7$ satisfies
\[
 \vol_7(P_*)<\vol_7(R)=\frac{12\sqrt3}{7!}.
\]
\end{remark}

\section*{Acknowledgments}
The authors thank Gabriel Jarry-Bolduc for pointing out the error in \cite{HL}.

\section*{AI statement}
The authors used ChatGPT Pro to find the counterexample in Section~\ref{sec:pentagon-local-maximum}. The proofs written in this section were significantly simplified and rewritten by the authors. The authors take full responsibility for the content of this paper.

\end{document}